\documentclass[11pt,twoside]{article}

\usepackage{amsfonts}
\usepackage{amssymb}
\usepackage{amsmath}
\usepackage{graphicx}
\usepackage{hyperref}
\numberwithin{equation}{section}
\newtheorem{Prop}{\bf Proposition}[section]

\newtheorem{defn}{\bf Definition}[section]
\newtheorem{Rem}{\bf Remark}[section]
\newtheorem{Ex}{\bf Example}[section]

\begin{document}
\def \b{\Box}

\begin{center}
{\Large {\bf On finite almost groupoids}}

\end{center}

\begin{center}
{\large{\bf Gheorghe  Ivan}}
\end{center}

\setcounter{page}{1}
\pagestyle{myheadings}

{\bf Abstract}: The main purpose of this paper is to describe some elementary methods   
  to construct finite almost groupoids. Two representative examples of finite almost groupoids are also shown.
{}
.

\section{Introduction}

The notion of groupoid from an algebraic point of view was first introduced  by H. Brandt in a 1926 paper \cite{brandt26}. From this setting a groupoid (in the sense of Brandt)
can be thought of as a generalization of a group in which only certain multiplications are possible and it contains several  units elements. It is very important to note that the definition of the groupoid can be 
presented in the following three equivalent ways: from an axiomatic point of view as  that of group  (\cite{ pata18}), from an approach in terms of category theory (\cite{mapi22}) and as
 a particular case of an universal algebra (\cite{ivan02}).

A special field in groupoid theory is dedicated to the study of finite Brandt  groupoids. More details and results on basic properties of finite groupoids as well as their use in different areas of science, can be found
 in the papers (\cite{beglpt21, miva02, miva03, mapi22, pata18})

The Brandt groupoids were generalized by C. Ehresmann in \cite{ehre50}. C. Ehresmann added further structures (topological and differentiable as well as algebraic)
to groupoids, thereby introducing them as a tool in topology and differential geometry. The topological and differentiable  groupoids  have been studied by many mathematicians with different 
approaches (\cite{guric14,  ivan99, miva05}). Also. the topological and differentiable groupoids endowed with supplementary structures (for instance Lie groupoids,  Lie algebroids  (\cite{miv03,  miva06, mack87}), 
play an essential role by their applications in analysis, differential geometry,  mechanics  and in the study  of classical and fractional dynamical systems 
 (\cite{ igim11, giom13, mlag, migo09, mack87, rare01}).

The concept of structured groupoid  is obtained by adding another algebraic structure such that the composition of groupoid is compatible with the operation of the added algebraic structure. 
The most important types of structured groupoids are  the following: group-groupoid  (\cite{brspen76, miva15})  and vector space-groupoid (\cite{miva13}).

Another generalization of the notion of group is that of  almost groupoid.. This new algebraic structure  was defined by Mihai Ivan in the paper \cite{miva23}.  It is very important
 to note that the groups category  is a subcategory of the category of almost groupoids and the almost groupoids category is a subcategory of groupoids category (\cite{ivan24, miva26a}).

The paper is organized as follows.  Section 2 is devoted to giving basic definitions and some results related to almost  groupoids. In Section 3  we present  two representative examples of 
finite almost groupoids. Section 4 describes four  elementary methods for constructing various almost groupoids of finite order.\\[0.5cm]

\section{  A brief presentation of the concept of an almost groupoid}
\indent

Firstly, we will give the definition of an almost groupoid from a purely algebraic point of view.
\begin{defn}(\cite{miva23})
{\rm   An {\it almost groupoid $ G$ over} $ G_{0}$   is a pair
$( G, G_{0} )$ of nonempty sets such that $~G _0\subseteq G,~ $ endowed with a surjective map
$\theta: G \to G_{0}$, a partially binary operation $~ m :G_{(2)}\rightarrow G ,~(x,y)\longmapsto  m ( x,y):=x\cdot y,~$ where\\
$~~~~~~~~~~~~~~~~~~~~~~~~~~~~ G_{(2)}:= \{ (x,y)\in G\times G | \theta(x) = \theta(y) \}$ \\
and a map $\iota:G \rightarrow G ,~~x\longmapsto \iota(x):=x^{-1},$ satisfying the following properties:\\
$({\bf AG1})~$ ({\it associativity})$~~(x\cdot y)\cdot z=x\cdot (y\cdot z)~$ in the sense that if
one of two products $ (x\cdot y)\cdot z $ and $ x\cdot (y\cdot z) $ is defined,
then the other product is also defined and they are equals;\\
$({\bf AG2})~$ ({\it units}): for each
$ x\in G~\Rightarrow~(\theta(x),x),~(x,\theta( x))\in G _{(2)}$
and  we have\\ $ \theta(x)\cdot x= x \cdot \theta(x)= x;$\\
$({\bf AG3})~$ ({\it inverses}): for each $ x\in G~\Rightarrow~(x, x^{-1}),~( x^{-1}, x) \in G_{(2)} $
 and we have\\ $ x\cdot x^{-1}= x^{-1}\cdot x= \theta(x).$}
\end{defn}
\markboth{G. Ivan}{On finite almost groupoids}
If $ G $ is an almost groupoid over $ G_{0}, $  we will sometimes write $x\cdot y $ or $ x y$ for $ m(x,y). $ Also, the set $ G_{(2)} $ is called  the {\it set of composable pairs} of $ G. $

 An almost groupoid $ G $ over $ G_{0} $  with the \textit{structure functions} $ \theta
$ ({\it units map}),$ m $ ({\it multiplication}) and $ \iota $ ({\it inversion}), is denoted by $ (G, \theta,  m, \iota, G_{0}).~$  Whenever we write a product in a given almost groupoid, we are
assuming that it is defined.

In view of Definition 2.1, if $ x,y, z\in G, $ then:

 $(i)~~$ the product $~~x\cdot y\cdot z := (x\cdot y)\cdot z ~~$ {\it is defined} $~~~ \Leftrightarrow ~~~ \theta(x)=\theta (y) =\theta (z). $

$(ii)~~ \theta(x)\in G_{0} $ is {\it the unit} of $ x $ and  $ x^{-1}\in G $ is the {\it inverse} of $ x.$\\

For an almost groupoid $ G $  over $ G_{0}, $  we will use the following notations:  $ (G, \theta, m, G_{0} ) $
or $ (G, G_{0} ). $  Furthermore,  $ G_{0} $ is called the {\it units set} of $ G. $

The basic properties of the almost groupoids are given in the following two propositions.
\begin{Prop}   (\cite{miva23}) If $ (G,\theta,  m, \iota, G_{0}) $ is an almost groupoid, then:

$(i)~~~\theta(u)=u,~(\forall)u\in G_{0}.$

$(ii)~~u\cdot u=u ~$ and $~\iota (u)=u,~(\forall)u\in G_{0}.$

$(iii)~\theta(x\cdot y) =\theta (x), ~(\forall ) ( x,y ) \in G _{(2)}.$

$(iv)~\theta ( x^{-1}) =\theta ( x)~$ and $~\theta(\theta(x))= \theta(x), ~~  (\forall) x\in G.$

$(v)~ $  if $~(x,y)\in G_{(2)},$ then $~(y^{-1},x^{-1})\in G_{(2)}~ $ and $~(x\cdot y)^{-1}=y^{-1}\cdot x^{-1}.$

{\it(vi)}$~(x^{-1})^{-1}=x, ~~(\forall) x\in G.$

$(vii)~$  If $~ x,y\in G,~$  then:  $~~ x\cdot y ~~$ is defined $~~~\Leftrightarrow~~~ y\cdot x~~$  is defined.

$(viii)~ (\forall)~ a\in G~~\Rightarrow ~~$ the products $~ a^{2}:= a\cdot a, ~ a^{3}:= a^{2}\cdot a~ $ are defined
\end{Prop}

\begin{Prop} Let $ (G,\theta,  m, \iota, G_{0}) $  be an almost groupoid. For each $ u \in G_{0}, $ the set $ G(u):=\theta^{-1}(u)= \{ x\in G | \theta(x)= u \} $ is
a group.
\end{Prop}
The group $ G(u) $ for $ u\in G_{0} $ is called the {\it isotropy group} of $ G $ at $ u.$
\begin{defn}
{\rm   An {\it almost groupoid $ G$ over} $ G_{0}$ is called {\it abelian} or {\it commutative} if the isotropy group $ G(u) $ is abelian for all $ u\in G_{0}. $}
\end{defn}
\begin{Ex}
{\rm $(i)~$ A group $ G $ having $ e $ as unity, is an almost groupoid over   $ \{e
\}$ with respect to structure functions: $~\theta (x): = e, ,(\forall)x\in G; ~G_{(2)}= G\times G,~ m (x,y):= xy,~ (\forall) x,y\in G
  $ and $ \iota:G \to G,~\iota(x):= x^{-1}, (\forall)x\in G.$

$(ii)~$ A nonempty set $ G_{0} $ may be regarded to be an
almost groupoid over $ G_{0}, $ called the {\it null almost groupoid} associated
to $ G_{0}. $ For this, we take $~ \theta=\iota = Id_{G_{0}} $ and\\
 $ u\cdot u = u, ~(\forall)  u\in G_{0}.$}
\end{Ex}
\begin{Ex}
{\rm Let $ G = {\bf R}\times {\bf R} = {\bf R}^{2}~ $ and $ G_{0} = {\bf R}\times \{0\}. $  Then
$ (G, \theta, \oplus, \iota, G_{0})~$ is an almost groupoid, where the set $~G_{(2)}~$ and  its structure functions are given by:\\
$\theta : G={\bf R}^{2}~ \rightarrow~ G_{0}, (a,b)~\rightarrowtail \theta (a,b):=(a,0);$\\
$ G_{(2)} = \{ ((a,b), (c, d))\in G \times G ~|~ \theta (a,b) =\theta (c, d)\} = \{ ((a,b), (c, d))\in G \times G ~|~ a=c \};$\\
$(a,b)~\oplus~(a,d):=(a, b+d),~ (\forall)~a,b,d \in {\bf R}~~$ and $~~\iota(a,b):=(a,-b), (\forall)~a,b\in {\bf R}. $

It is easy to verify that the conditions $ ({\bf AG1}) - {\bf AG3}) $ of Definition 2.1 hold. First, we consider $~ x, y, z\in G ,~$ where $~x=(a_{1}, b_{1}), y=(a_{2}, b_{2}), z=(a_{3}, b_{3}). $  The product $ x\cdot y \cdot z $ is defined if and only if $~a_{1} = a_{2} = a_{3}.$ We have:\\
$ (1)~~~(x\oplus y)\oplus z= ((a_{1}, b_{1})\oplus (a_{1}, b_{2}))\oplus (a_{1}, b_{3})= (a_{1}, b_{1}+b_{2})\oplus (a_{1}, b_{3})= (a_{1}, b_{1}+ b_{2}+ b_{3}) =x\oplus (y\oplus z); $\\
$ (2)~~~x\oplus \theta(x)= (a_{1}, b_{1})\oplus \theta(a_{1}, b_{1}))= (a_{1}, b_{1})\oplus(a_{1}, 0)=(a_{1}, b_{1}+0)= x =\theta(x)\oplus x;$\\
$ (3)~~~x\oplus \iota(x)= (a_{1}, b_{1})\oplus \iota(a_{1}, b_{1}))= (a_{1}, b_{1})\oplus(a_{1}, -b_{1})=(a_{1}, 0)= \theta(x)= \iota(x)\oplus x.$}\\[-0.5cm]
\end{Ex}
\begin{defn}
{\rm  Let $(G ,\theta, m, \iota, G_{0})$ be an almost groupoid. A pair of nonempty subsets $(H,H_{0})$
where $ H\subseteq G $ and ${H_0}\subseteq G_{0} $, is called
\textit{almost subgroupoid} of $ G, $ if:

$(1.1)~~\theta (H)=H_{0};$

$(1.2)~~H $ is closed under multiplication and inversion,
that is:\\[0.1cm]
$(1.2.1)~(\forall)~x,y\in H$  such that $(x,y)\in G_{(2)}
\Longrightarrow ~x\cdot y\in H;$\\[0.1cm]
 $~(1.2.2)~(\forall)~x\in
H\Longrightarrow x^{-1}\in H.$}
\end{defn}
\begin{defn}
{\rm Let $(H,H_{0})$ be an almost subgroupoid of the almost groupoid $ (G,G_{0}).$

{\it(i)} $ (H, H_{0}) $ is said to be a {\it wide almost subgroupoid} of $ (G, G_{0} ), $ if $~H_{0}= G_{0},$   that is  $ H $  and $ G $  have the same units.

{\it(ii)} A wide almost subgrupoid $ (H,H_{0})$  of $ (G,G_{0}),$  is called {\it normal almost subgroupoid,} if for all $ g\in G $ and for all
 $ h \in H $ such that the product $ g\cdot h\cdot {g^ {-1}} $ is defined, we have $ g\cdot h\cdot {g^ {-1}}\in H .$}
\end{defn}
\begin{Ex}
{\rm $~(i)~$ Each subgroup (resp., normal) of the group $ ~(G, \{e\}) ~$  is a wide almost subgroupoid (resp., normal) of the almost groupoid $ ~(G, \{e\}). ~$\\
$~(ii)~$ $ G_{0} $ is a normal almost subgroupoid of the almost groupoid  $ (G, G_{0}). $ }
\end{Ex}
\begin{Prop} (\cite{miva24}) Let $ (G, G_{0}) $  be an almost groupoid.  Then:\\
$(i)~~$ The isotropy group  $~G(u), u\in G_{0}~$ is an almost subgroupoid of $ G. $\\
$(ii)~~$  The set $~Is(G) = \cup_{u\in G_{0}}G(u)\subset G~$ is a normal almost subgroupoid of $~G.~$
\end{Prop}
The almost groupoid $~(Is(G), G_{0}) $ is called the {\it isotropy almost subgroupoid} of $~G. $

Let  $~(G,  G_{0}) $  be an almost groupoid and $ a\in G.$   We define the set $ <a> $, given by:\\[-0.4cm]
\begin{equation}
\begin{array}{l}
< a> =\{ a^{n} ~|~(\forall)~n\in {\bf Z}\},~\hbox{where}~~ a^{0}=\theta (a),~~a^{n}= a^{n-1}\cdot a,~~a^{-n}=(a^{-1})^{n},~n\in {\bf N}^{\ast}.\\
\end{array}\label{2.1}
\end{equation}
The set $<a>$ is an almost sugbroupoid,  called the {\it cyclic almost subgroupoid generated by} $ a\in G. $
\begin{Rem}~{\rm Let $~(G, G_{0}~$ be an almost groupoid  and $~a\in G.$  Then:\\
$(i)~~~ < a >\subset G(\theta(a))~~$ and $~<a>~$ is a subgroup of the isotropy group $~G(\theta(a)). $\\
$(ii)~$ If $~(\exists)~ n\in {\bf N}, ~n\geq 2~ $ such that $~a^{n} =\theta(a),$ then  $ < a > $ is a cyclic subgroup of order $ n~ $ and
$~<a>  =\{ \theta (a), a, a^{2}, ..., a^{n-1} \}.$}
\end{Rem}
\begin{defn}
{\rm  {\it (i)~} Let $ (G, \theta, m, \iota, G_{0}) $ and $ (G^{\prime}, \theta^{\prime}, m^{\prime}, \iota^{\prime}, G_{0}^{\prime}) $ be two
almost groupoids. A {\it morphism of almost groupoids} or {\it almost groupoid
morphism} from $ (G, G_{0}) $ into $ (G^{\prime}, G_{0}^{\prime}) $ is a pair $(f, f_{0}) $
of maps, where $ f:G \to G^{\prime} $ and $ f_{0}: G_{0} \to
G_{0}^{\prime} $ such that the following conditions hold:

$(1)~~~f(m(x,y)) = m^{\prime}(f(x),f(y))~~~\forall (x,y)\in
G_{(2)};$

$(2)~~~\theta^{\prime}\circ f = f_{0} \circ
\theta. $

{\it (ii)~} An almost groupoid morphism $ (f, f_{0}): (G, G_{0}) \to (G^{\prime},
G_{0}^{\prime})$ such that $ f $ and $f_{0}$ are bijective maps, is
called {\it isomorphism of almost groupoids}.

{\it (iii)~}  If  $ (f, f_{0}): (G, G_{0}) \to (G^{\prime}, G_{0}^{\prime})$ is an isomorphism,  
 we say that $ G~$ and $~G^{\prime}~$  are isomorphic almost groupoids and we will write $~ G \cong  G^{\prime}.$}
\end{defn}
\begin{Rem}~{\rm For the  definition and basic results concerning almost  groupoid morphisms,the interesting reader may consult papers (\cite{ivan24, ivan25, miva26}.)}\\[-0.7cm]
\end{Rem}

\section{Two examples of finite almost groupoids}

Let  $(G,G_{0})$  be an almost groupoid such that  $\mid G\mid =n.$ Then the units set  $G_{0}$  is a finite set. If  $\mid G_{0}\mid =m,$  then  $1\leq m\leq n.$

A finite almost  groupoid  $(G,G_{0})$  such that  $\mid G\mid =n$ and  $\mid G_{0}\mid =m$ will be called a {\it almost groupoid of type $(n;m).$ }

Each finite group  $G$ with  $n $ elements is an almost groupoid of type $(n;1), $ see Example 2.1(i).

Let $ G_{0}~$ be a finite set with $m $ elements ($m\geq 1$). The null almost groupoid associated to $ G_{0} $  (see, Example 2.1(ii) ) is an almost groupoid of type $(m;m).$
\begin{Rem}
{\rm ~(i)~  {\it  The pair groupoid over a finite set}.  For the definition of a groupoid see \cite{ivan02}. Let $~X=\{1, 2, \ldots, n\}.~$  The set  $~\Gamma = X \times X~$ is a groupoid with respect to rules:  $~\alpha(x,y) = (x,x),~ \beta(x,y) = (y,y),~$ the elements $~ (x,y)~$ and $~(y^{\prime},z)~$
are composable in $~\Gamma~\Leftrightarrow~y^{\prime} = y~$ and we take $~(x,y)\cdot (y,z) = (x,z)~$ and the inverse of $~(x,y)~$ is defined by $~(x,y)^{-1} = (y,x).~$\\
This groupoid  is called the {\it pair groupoid} associated to $~X~$ and it is denoted with $~{\cal PG}(n).~$ The unit set of this groupoid is   $~{\cal PG}_{0}(n)= \{ (x,x)~|~ x\in X\}.~$  The groupoid $~({\cal PG}(n), {\cal PG}_{0}(n))~$ {\bf is not an almost groupoid}, because
$~\alpha(x,y)=(x,x)\neq \beta(x,y)=(y,y) ~$ for  $ x\neq y.$}
\end{Rem}
In the following we give two representative examples of finite almost groupoids.

{\bf Example 3.1. The almost groupoid associated to quaternion group $~Q_{8} $}

In this subsection we describe the construction  of a finite almost groupoid. For this purpose, we give a briefly presentation of the quaternion group.

 The quaternion group is well known as an abstract group. This is a finite group of order eight, denoted by $~Q_{8}.$ In the paper \cite{hase14}, Hart and Sagerman provided interesting ways to represent
 $~Q_{8} $  as the symmetry of some physical objects (as an example, one visualizes the actions of $~Q_{8} $ on a hypercube).

The real quaternions $ \mathbb{H}~$ are a number system that extends the real numbers, similarly to the way in which the complex numbers also extend the real numbers. More precisely,

$~\mathbb{H} = \{ a + b i+ c j+ d k~|~ a, b, c, d \in {\bf R},~ i^{2} = j^{2} = k^{2} = i j k =- 1\}.$

The quaternion group consists of eight elements of $~\mathbb{H} $  under multiplication, and namely $~Q_{8} = \{ \pm 1, \pm i, \pm j, \pm k\} \subset \mathbb{H}. $

The following calculation rules are used to complete the multiplication table for $~Q_{8}$:\\
 $ i^{2} = j^{2} = k^{2}= -1, ~ i j = k= -j i, ~  j k= i= -k j~ \hbox{and}~ k i = j= -i k.$

 The quaternion group $ Q_{8} $ is non-abelian, but every subgroup is normal. Denote the elements of $~Q_{8}~$ with $ q_{m}~$ for $~m=\overline{1,8},$ where\\
  $~q_{1}=1,~q_{2}=-1,~q_{3}=i,~q_{4}=-i,~q_{5}=j,~q_{6}=-j,~q_{7}=k,~q_{8}=-k.$ 

Let $ B_{2}=\{ 0, 1\}~$ a set consisting of two elements. We now define an almost groupoid  structure on the set $ G:=B_{2}\times Q_{8}= \{ (a, q_{m}) ~|~ a\in B_{2},~ g_{m}\in Q_{8}~\hbox{for}~m=\overline{1,8}\}.$

Let $ G_{0} = \{ (a, q_{1}) | a\in B_{2}\}. $  Then $~ (G, \theta, \odot, \iota, G_{0})~$ is an almost groupoid over $ G_{0}, $ where  the set of
composable pairs $~ G_{(2)}~$ and  its structure functions are given by:\\
$\theta : G=B_{2}\times Q_{8}~ \rightarrow~ G_{0}, (a, q_{m})~\rightarrowtail \theta (a, q_{m}):=(a, q_{1});$\\
$ G_{(2)} = \{ ((a, q_{m}), (b, q_{n}))\in G^{2}~|~\theta (a, q_{m}) =\theta (b, q_{n})\} = \{ ((a, q_{m}), (b, q_{n}))\in G^{2}~|~ a=b \};$\\
$(a, q_{m})~\odot~(a, q_{n}):=(a, q_{m} q_{n}),~ (\forall)~a \in B_{2}~, q_{m}, q_{n}\in Q_{8}~$ and\\
$\iota(a, q_{m}):=(a, q_{m}^{-1}), (\forall)~a\in B_{2},~q_{m}\in Q_{8}. $

It is easy to verify that the conditions $ ({\bf AG1}) - {\bf AG3}) $ of Definition 2.1 hold. First, we consider $~ x, y, z\in G ,~$ where
$~x=(a, q_{m}), y=(b, q_{n}), z=(c, q_{p}). $  The product $ x\odot y \odot z $ is defined if and only if $~a = b = c.$ We have:\\
$ (1)~~~(x\odot y)\odot z= ((a, q_{m})\odot (a, q_{n}))\odot (a, q_{p})= (a, q_{m} q_{n})(a, q_{p})=
 (a, q_{m} q_{n} q_{p}) =x\odot (y\odot z); $\\
$ (2)~~~x\odot \theta(x)= (a, q_{m})\odot \theta(a, q_{m}))= (a, q_{m})\circ (a, q_{1})=(a, q_{m} q_{1})= (a, q_{m})= x =\theta(x)\odot x;$\\
$ (3)~~~x\odot \iota(x)= (a, q_{m})\odot \iota(a, q_{m}))= (a, q_{m})\odot (a, q_{m}^{-1})= (a, q_{m} q_{m}^{-1})= (a, q_{1})=
 \theta(x)= \iota(x)\odot x.$

We conclude that $ G = B_{2}\times Q_{8}~$ is an almost groupoid over $ G_{0}=\{ (0, q_{1}),~(1, q_{1})\}.~$  Observe that $~ (G, G_{0})~$ is a finite almost groupoid of order $~16.$ This almost groupoid is called the {\it almost groupoid associated to $ Q_{8} $}.

$\bullet~~$ We denote the pairs of $~G= B_{2}\times Q_{8} $ by $~G=\{ u_{1}, u_{2}, g_{1}, g_{2}, . . ., g_{13}, g_{14} \}, $  where\\
$u_{1}=(0, q_{1}),~ u_{2}=(1, q_{1}),~ g_{r}= (0, q_{r})~$ for $~r=\overline{2,8}~$ and $~g_{s}= (1, q_{s})~$ for $~s=\overline{2,8}.$

 More exactly:\\
$u_{1}=(0, 1),~u_{2}=(1, 1),~g_{1}=(0,-1),~g_{2}=(0,i),~g_{3}=(0,-i),~g_{4}=(0,j),$\\
$g_{5}=(0,-j),~g_{6}=(0,k),~g_{7}=(0,-k),~g_{8}=(1,-1),~g_{9}=(1,i),~g_{10}=(1,-i),$\\
$g_{11}=(1,j),~g_{12}=(1,-j),~g_{13}=(1,k),~g_{14}=(1,-k).$

{\small
$$\begin{array}{|r|c|c|c|c|c|c|c|c|c|c|c|c|c|c|c|c|} \hline
       g    & u_{1} & u_{2} & g_{1} & g_{2} & g_{3} & g_{4} & g_{5} & g_{6} & g_{7} & g_{8} & g_{9} & g_{10} & g_{11} & g_{12} & g_{13} & g_{14}\\ \hline
  \theta(g) & u_{1} & u_{2} & u_{1} & u_{1} & u_{1} & u_{1} & u_{1} & u_{1} & u_{1} & u_{2} & u_{2} & u_{2} & u_{2} & u_{2} & u_{2} & u_{2} \cr \hline
     \iota(g)  & u_{1} & u_{2}  & g_{1} & g_{3} & g_{2} & g_{5} & g_{4} & g_{7} & g_{6} & g_{8} & g_{10} & g_{9} & g_{12} & g_{11} & g_{14} & g_{13}\cr \hline
\end{array}$$
We now give some examples for completing the above tables:\\
$\theta(u_{2}) =\theta(1,1)=(1,1)=u_{2};~~~~~~~~~~~~~~~\theta(g_{5})=\theta(0, -j)= (0, 1)=u_{1}.$\\
$\iota(u_{1})=\iota(0,1)=(0,1^{-1})=(0, 1)= u_{1};~~
\iota(g_{4})=\iota(0,j)=(0, j^{-1})=(0,-j)=g_{5};$\\
$ G(u_{1}) = \{ u_{1}, g_{1}, g_{2},  g_{3}, g_{4}, g_{5}, g_{6}, g_{7},\},~~~~G(u_{2}) = \{ u_{2}, g_{8}, g_{9},  g_{10}, g_{11}, g_{12}, g_{13}, g_{14}\}.$

The multiplication operation $~\odot $ on  $~G= B_{2}\times Q_{8}~$ is given in the following table:
{\small
$$\begin{array}{|r|c|c|c|c|c|c|c|c|c|c|c|c|c|c|c|c|} \hline
\odot  & u_{1} & u_{2} & g_{1} & g_{2} & g_{3} & g_{4} & g_{5} & g_{6} & g_{7} & g_{8} & g_{9} & g_{10}& g_{11}& g_{12}& g_{13}& g_{14}\\ \hline
u_{1}  & u_{1} &  & g_{1} & g_{2} & g_{3} & g_{4} & g_{5} & g_{6} & g_{7}  &  &  & &   &  &  & \cr \hline
u_{2}  &  & u_{2}  &  &  &  &  &  &  &  & g_{8} & g_{9} & g_{10}& g_{11}  & g_{12} & g_{13} & g_{14}\cr \hline
g_{1}  & g_{1} &  & u_{1} & g_{3} & g_{2} & g_{5} & g_{4} & g_{7} & g_{6} &   &  & &   &  &  &  \cr \hline
g_{2}  & g_{2} &  & g_{3} &  g_{1} & u_{1} & g_{6} & g_{7} & g_{5} & g_{4} &  &  & &   &  &  &\cr \hline
g_{3}  & g_{3} &  & g_{2} & u_{1} & g_{1} & g_{7} & g_{6} & g_{4} & g_{5}  &  &  & &   &  &  &   \cr \hline
g_{4} & g_{4} & & g_{5} & g_{7} & g_{6} & g_{1} & u_{1} & g_{2} & g_{3} & &  & &   &  &  & \cr \hline
g_{5}  & g_{5}  &  & g_{4} & g_{6} & g_{7} & u_{1} &  g_{1} &  g_{3} &  g_{2} & &  &  &   &  &  &  \cr \hline
g_{6} & g_{6} &  &  g_{7} &  g_{4} &  g_{5} &  g_{3} & g_{2} & g_{1} & u_{1} &  &  &  &   &  &  & \cr \hline
g_{7}  & g_{7} &  &  g_{6} &  g_{5} &  g_{4} &  g_{2} &  g_{3} & u_{1} & g_{1} &  &  &  &   &  &  &   \cr \hline
g_{8} &  & g_{8} &  &  & &  & &  &  & u_{2} & g_{10} & g_{9} &  g_{12} & g_{11} & g_{14} & g_{13}  \cr \hline
g_{9}  &  & g_{9}  & &  & & &  &  &  & g_{10} & g_{8} & u_{2} & g_{13}  & g_{14} & g_{12} & g_{11}\cr \hline
g_{10} &  & g_{10} &  & &  &  & &   &  & g_{9} & u_{2} & g_{8} & g_{14}  & g_{13} & g_{11} & g_{12} \cr \hline
g_{11}  &  & g_{11} &  &  &  &  &  &  &  & g_{12} & g_{14} & g_{13} & g_{8}  & u_{2} & g_{9} & g_{10} \cr \hline
g_{12} &  & g_{12} &  &  & &  & &  &  & g_{11} & g_{13} & g_{14} & u_{2}  & g_{8} & g_{10} & g_{9} \cr \hline
g_{13}  &  & g_{13}  & &  & & &  &  &  & g_{14} & g_{11} & g_{12} & g_{10}  & g_{9} & g_{8}  & u_{2}\cr \hline
g_{14} &  & g_{14} &  & &  &  & &   &  & g_{13} & g_{12} & g_{11} & g_{9}  & g_{10}  & u_{2} & g_{8} \cr \hline
\end{array}.~$$}
For to illustrate the calculation of the elements $ x \odot y $ for $ x,y \in G ~$ we give the following examples:\\
$u_{1}\odot g_{4}= (0,1)\odot (0, j)= (0, 1\cdot j)=(0, j)=g_{4};~~g_{2}\odot  g_{5}= (0, i)\odot (0,-j)=(0, -k)=g_{7};$\\
$g_{7}\odot g_{7}= (0, k)\odot (0, k)= (0, k^{2})=(0, -1)=g_{1};~~g_{9}\odot g_{13}= (1, i)\odot (1, k)= (0, i k)=(1, -j)=g_{12}.$\\

The absence of the element from the ligne  $~l_{i}~$ and the column $~c_{j}~$ in the table of composition law $~\odot~$ indicates the fact that the pairs $~x=(a, q_{m})\in G~$ and $~y=(b, q_{n})\in G~ $ are not composables. For example, the element $~g_{2}\odot g_{8} ~$ is not defined, since $ \theta(g_{2})=u_{1},~ \theta(g_{8})= u_{2}~$  and $~u_{1}\neq u_{2}. $

The cyclic almost subgroupoid generated by $ g_{3}= (0,-i ) $ is $ <g_{3}> =\{ u_{1}, g_{1}, g_{2}, g_{3}\}, $  since $~g_{3}^{2} = g_{3}\odot g_{3}=g_{1}, ~g_{3}^{3} = g_{1}\odot g_{3}= g_{2} $~ and $~g_{3}^{4} = g_{2}\odot g_{3}= u_{1}.~$ 

It is easy to observe that the isotropy almost subgroupoid $ Is(G) $  of $ G~$ satisfy the relation $ Is(G) = G.~$  Also,  $ G = B_{2}\times Q_{8} $ is
a non commutative almost groupoid, since $~ g_{2}, g_{6} \in G~$ and $~g_{2}\odot g_{6} = g_{5}\neq g_{6}\odot g_{2}=g_{4}.$
Finally,  $ G = B_{2}\times Q_{8} $ is an almost groupoid of type $(16;2).$\\[-0.2cm]

{\bf Example 3.2. The almost groupoid associated to group $~{\bf Z}_{6} $ }\\

Consider the group $~({\bf Z}_{6}, + ) $ of integers modulo $ 6, $ where $~{\bf Z}_{6} = \{ 0, 1, 2, 3, 4, 5 \}~$ and the subgroup $~H =\{ 0, 2, 4\} \subset {\bf Z}_{6}. $\\
Let $~ G:= H \times {\bf Z}_{6}~$ and $ G_{0}:=\{ (0,0), (0,1), (0,2), (0,3), (0,4), (0,5)\} \subset G. $  Then
$ (G, \theta, \ominus, \iota, G_{0})~$ is an almost groupoid over $ G_{0}, $ where  the set of
composable pairs $~ G_{(2)}~$ and  its structure functions are given by:\\
$\theta : G=H\times {\bf Z}_{6}~ \rightarrow~ G_{0}, (a,b)~\rightarrowtail \theta (a,b):=(0,b-a);$\\
$ G_{(2)} = \{ ((a,b), (c, d))\in G^{2}~|~\theta (a,b) =\theta (c, d)\} = \{ ((a,b), (c, d))\in G^{2}~|~b-a=d-c\};$\\
$(a,b)~\ominus~(c,d):=(a+c, b+c),~ (\forall)~a, b, c, d \in {\bf Z}_{6}~~$ and\\
 $\iota(a,b):=(-a,b-2 a), (\forall)~a,b\in {\bf Z}_{6}. $

It is easy to verify that the conditions $ ({\bf AG1}) - {\bf AG3}) $ of Definition 2.1 hold. For this, let $~ x, x_{1}, x_{2}\in G ,~$ where $~x=(a, b), x_{1}=(a_{1}, b_{1}), x_{2}=(a_{2}, b_{2}) $
with $~a, a_{1}, a_{2} \in H $ and $~b, b_{1}, b_{2}\in {\bf Z}_{6}.~$  The element  $ x\ominus x_{1} \ominus x_{2} $ is defined $~~\Leftrightarrow~~b-a= b_{1}- a_{1} = b_{2}-a_{2}.$ We have:\\
$ (1)~~~(x\ominus x_{1})\ominus x_{2}= ((a, b)\ominus (a_{1}, b_{1}))\ominus (a_{2}, b_{2})= (a +a_{1}, b +a_{1})\ominus (a_{2}, b_{2})= \\
(a +a_{1}+a_{2}, b_{1}+ a_{1}+ a_{2}) =x\ominus (x_{1}\ominus x_{2}); $\\
$ (2)~~~x\ominus\theta(x)= (a, b)\ominus \theta(a, b)= (a, b)\ominus(0, b-a)=(a, b)= x =\theta(x)\ominus x;$\\
$ (3)~~~x\ominus \iota(x)= (a, b)\ominus \iota(a, b))= (a, b)\ominus(-a, b-2a)=(0, b-a)= \theta(x)= \iota(x)\ominus x.$

We conclude that $ G = H\times {\bf Z}_{6}~$ is an almost groupoid over $ G_{0}.~$  Observe that $~G= \{ u_{i}, p_{j}\in H\times {\bf Z}_{6}~|~ i=\overline{1,6}, j=\overline{1,12}\}~$ is a finite almost groupoid of order $ 18, $ where:\\
$~u_{1}=(0,0),~ u_{2}=(0,1),~ u_{3}=(0,2),~ u_{4}=(0,3),~ u_{5}=(0,4),~ u_{6}=(0,5),$\\
$~p_{1}=(2,0),~ p_{2}=(2,1),~ p_{3}=(2,2),~ p_{4}=(2,3),~ p_{5}=(2,4),~ p_{6}=(2,5),~$\\
$~p_{7}=(4,0),~ p_{8}=(4,1),~ p_{9}=(4,2),~ p_{10}=(4,3),~ p_{11}=(4,4),~ p_{12}=(4,5).$
{\small
$$\begin{array}{|r|c|c|c|c|c|c|c|c|c|c|c|c|c|c|c|c|c|c|} \hline
       g    & u_{1} & u_{2} & u_{3} & u_{4} & u_{5} & u_{6} & p_{1} & p_{2} & p_{3} & p_{4} & p_{5} & p_{6} & p_{7} & p_{8} & p_{9} & p_{10} & p_{11} & p_{12}\\ \hline
  \theta(g) & u_{1} & u_{2} & u_{3} & u_{4} & u_{5} & u_{6} & u_{5} & u_{6} & u_{1} & u_{2} & u_{3} & u_{4} & u_{3} & u_{4} & u_{5} &  u_{6} &  u_{1}& u_{2} \cr \hline
     \iota(g)  & u_{1} & u_{2} & u_{3} & u_{4} & u_{5} & u_{6} & p_{9} & p_{10} & p_{11} & p_{12} & p_{7} & p_{8} & p_{5} & p_{6} & p_{1} & p_{2}&p_{3} & p_{4}\cr \hline
\end{array}$$
$$\begin{array}{|r|c|c|c|c|c|c|} \hline
             u     &    u_{1}           &   u_{2}            &   u_{3}   & u_{4}   &  u_{5} & u_{6}   \\ \hline
G(u)   & \{ u_{1}, p_{3}, p_{11} \} & \{ u_{2}, p_{4}, p_{12} \} & \{ u_{3}, p_{5}, p_{7} \} & \{ u_{4},  p_{6}, p_{8} \} & \{ u_{5}, p_{1}, p_{9} \} & \{ u_{6}, p_{2}, p_{10} \} \cr \hline
\end{array}~$$}

We now give some examples for completing the above tables:\\
$\theta(u_{4}) =\theta(0,3)=(0,3-0)=u_{4};~~~~~~~~~~~~~~~\theta(p_{7})=\theta(4,0)= (0, 0-4)=(0,2)=u_{3}.$\\
$\iota(u_{6})=\iota(0,5)=(0, 5-2\cdot 0)=(0, 5)= u_{6};~~
\iota(p_{4})=\iota(2,3)=(-2, 3-2\cdot 2)=(4,5)=p_{12};$\\
$ G(u_{3}) = \{ u_{3}, p_{5}, p_{7}\}; ~~~~~~~~ G(\theta(p_{3}))= G(u_{1})=\{ u_{1}, p_{3}, p_{11}\}.$

The multiplication operation $~\ominus $ on  $~G= H\times {\bf Z}_{6}~$ is given in the following table:
{\small
$$\begin{array}{|r|c|c|c|c|c|c|c|c|c|c|c|c|c|c|c|c|c|c|} \hline
\ominus  & u_{1} & u_{2} & u_{3} & u_{4} & u_{5} & u_{6} & p_{1} & p_{2} & p_{3} &
p_{4} & p_{5} & p_{6} & p_{7} & p_{8} & p_{9} & p_{10} & p_{11} & p_{12}\\ \hline
u_{1}  & u_{1} &  &  &  &  &  &  &  &p_{3}  &  &  &  &  & &  &  & p_{11} &\cr \hline
u_{2}  &  & u_{2} &  &  &  &  &  &  &  & p_{4}  &  &  &  &  & &  & & p_{12}\cr \hline
u_{3}  &  &  & u_{3} &  &  &  &  &  &  &  & p_{5} &  & p_{7}  &  & &  & &\cr \hline
u_{4}  &  &  &  & u_{4} & & & &  &   &  &  & p_{6} & & p_{8}  &  & &  & \cr \hline
u_{5} &  &  &  &  & u_{5} & & p_{1} & & &  &  &  &  &  & p_{9} &  & &\cr \hline
u_{6}  &  &  &  &  &  &  u_{6} & & p_{2} & & & &  &  &  & & p_{10} & &\cr \hline
p_{1} &  &  &  &  & p_{1} &  & p_{9} & & & & & & &  & u_{5} &  & &\cr \hline
p_{2}  &  &  &  &  &  & p_{2} &  & p_{10} &  &  &  &  &  &  & & u_{6} & &\cr \hline
p_{3} & p_{3} &  &  &  & &  & & & p_{11} & & &  &  &  & &  & u_{1} &\cr \hline
p_{4}  &  & p_{4} & &  & & & &  &  & p_{12} & & & & & &  & & u_{2}\cr \hline
p_{5} &  &  & p_{5} & &  &  & & & & &  p_{7} &  & u_{3} & &  & & &\cr \hline
p_{6} &  & & & p_{6} &  & & &  &  & & & p_{8} & & u_{4} & &  & &\cr \hline
p_{7} & &  & p_{7} &  &  & & & & &  & u_{3} & & p_{5} & & &  & &\cr \hline
p_{8} &  & &  & p_{8} &  &  &  & & & & & u_{4} & & p_{6} &  &  & &\cr \hline
p_{9} & &  &  &  & p_{9} &  & u_{5} & & & & & & &  & p_{1} &  & &\cr \hline
p_{10} & &  &  &  &  & p_{10}  &  & u_{6} & & & & & &  &  & p_{2}  & &\cr \hline
p_{11} & p_{11} &  &  &  &  &  &  & & u_{1} & & & & &  &  &  & p_{3} &\cr \hline
p_{12} & & p_{12} &  &  &  &  &  & & & u_{2} & & & &  &  &  & & p_{4} \cr \hline
\end{array}.~$$}
For to illustrate the calculation of the elements $ x \ominus y $ for $ x,y \in G ~$ we give the following examples:\\
$u_{6}\ominus p_{10}= (0,5)\ominus (4,3)= (0+4, 5+4)=(4,3)=p_{10};$\\
$p_{4}\ominus p_{4}= (2,3)\ominus (2,3)= (2+2, 3+2)=(4,5)=p_{12};$\\
$p_{8}\ominus p_{6}= (4,1)\ominus (2,5)= (4+2, 1+2)=(0,3)=u_{4}.$

 The element $~p_{1}\ominus p_{10} ~$ is not defined, since $ \theta(p_{1})=\theta(2,0)= u_{5},~ \theta(p_{10})=\theta(4,3)= (0,3-4)=(0,5)= u_{6}~$  and $~u_{5}\neq u_{6}. $

It is easy to observe that the isotropy almost subgroupoid $ Is(G) $  of $ G~$ satisfy the relation $ Is(G) = G.~$  
Also, $~G = H\times {\bf Z}_{6}~$ is an almost groupoid  of type $(18;6).$\\[-0.7cm]

\section{Four ways to construct a finite almost groupoid}

In this section we provide some elementary methods to construct various almost groupoids of finite order.

{\bf 4.1. Construction of a finite almost groupoid starting from a given finite group}

Let $ B_{2}=\{ 0, 1\}~$ a set consisting of two elements and $~\Gamma=\{x_{1}=e, x_{2}, \ldots, x_{n}\} $ a multiplicative group, where  $ x_{1} $  is  its  unity. We now define an almost groupoid  structure on
 the set $ G:=B_{2}\times \Gamma= \{ (a, x_{j}) ~|~ a\in B_{2},~ j=\overline{1,n}\}.$\\

Let $ G_{0} = \{ (a, x_{1}) | a\in B_{2}\}. $  Then $~ (G, \theta, \odot, \iota, G_{0})~$ is an almost groupoid over $ G_{0}, $ where  the set of
composable pairs $~ G_{(2)}~$ and  its structure functions are given by:\\
$\theta : G=B_{2}\times \Gamma~ \rightarrow~ G_{0}, (a, x_{j})~\rightarrowtail \theta (a, x_{j}):=(a, x_{1});$\\
$ G_{(2)} = \{ ((a, x_{j}), (b, x_{k}))\in G^{2}~|~\theta (a, x_{j}) =\theta (b, x_{k})\} = \{ ((a, x_{j}), (b, x_{k}))\in G^{2}~|~ a=b \};$\\
$(a, x_{j})~\odot~(a, x_{k}):=(a, x_{j} x_{k}),~ (\forall)~a \in B_{2}~, x_{j}, x_{k}\in Q_{8}~$ and\\
$\iota(a, x_{j}):=(a, x_{j}^{-1}), (\forall)~a\in B_{2},~x_{j}\in \Gamma. $

It is easy to verify that the conditions $ ({\bf AG1}) - {\bf AG3}) $ of Definition 2.1 hold. 

We conclude that $ G = B_{2}\times \Gamma~$ is an almost groupoid over $ G_{0}=\{ (0, x_{1}),~(1, x_{1})\}.~$  Observe that $~ (G, G_{0})~$ is a finite almost groupoid of order $~2n.$ This almost groupoid is called the {\it almost groupoid associated to 
group $ \Gamma. $}

Also, $~G =B_{2}\times \Gamma~$is an almost groupoid  of type $(2n;2).$

\begin{Rem}~{\rm For  $~\Gamma= Q_{8},~$  the almost groupoid  $~B_{2}\times Q_{8}~$ described in Example 3.1 is obtained}.\\[-0.7cm]
\end{Rem}

{\bf 4.2. Construction of a finite almost groupoid starting from the group $ {\bf Z}_{n} $  and its subgroup}\\

Consider the group $~({\bf Z}_{n}, + ) $ of integers modulo $ n, $ where $~{\bf Z}_{n} = \{ c_{1}=0,  c_{2}=1,\ldots, c_{n-1}=n-2,  c_{n}=n-1 \}~$ and the subgroup $~H =\{ a_{1}=0,  a_{2}, \ldots,  a_{m}\} \subset {\bf Z}_{n}, $  where $~n\neq 1~$ and 
$ m $ is a divisor of  $ n.~$ \\
Let $~ G:= H \times {\bf Z}_{n}~$ and $ G_{0}:=\{ (0,c_{i})~|~c_{i}\in {\bf Z}_{n}, ~i=\overline{1,n}\} \subset G. $  Then $ (G, \theta, \ominus, \iota, G_{0})~$ is an almost groupoid over $ G_{0}, $ where  the set 
 $~ G_{(2)}~$ and  its structure functions are given by:\\
$\theta : G=H\times {\bf Z}_{n}~ \rightarrow~ G_{0}, (a,c)~\rightarrowtail \theta (a,c):=(0,c-a),~$ for all $~ a\in H~$ and $~c\in {\bf Z}_{n};$\\
$ G_{(2)} = \{ ((a,c), (a^{\prime}, c^{\prime}))\in G^{2}~|~\theta (a,c) =\theta (a^{\prime}, c^{\prime})\} = \{ ((a,c), (a^{\prime}, c^{\prime}))\in G^{2}~|~c-a=c^{\prime}-a^{\prime}\};$\\
$(a,c)~\ominus~(a^{\prime}, c^{\prime}):=(a+a^{\prime}, c+a^{\prime}),~ (\forall)~a, a^{\prime}, c,  c^{\prime} \in {\bf Z}_{n}~~$ and\\
 $\iota(a,c):=(-a,c-2 a), (\forall)~a,c\in {\bf Z}_{n}. $

It is easy to verify that the conditions $ ({\bf AG1}) - {\bf AG3}) $ of Definition 2.1 hold. 

We conclude that $ G = H\times {\bf Z}_{n}~$ is an almost groupoid over $ G_{0}=\{0\}\times {\bf Z}_{n}.~$   Observe that $~ (G, G_{0})~$ is a finite almost groupoid of order $~mn.$ This almost groupoid is called the {\it almost groupoid associated to 
pair $~({\bf Z}_{n}, H),~$}  where $ H $ is a subgroup of $ {\bf Z}_{n}.$ }

Also, $~G =H\times {\bf Z}_{n}~$i s an almost groupoid  of type $(mn;n).$

\begin{Rem}~{\rm For  $~n=6~$ and $~H=\{0, 2, 4\},~$  the almost groupoid  $~H\times {\bf Z}_{6}~$ described in Example 3.2 is obtained}.\\[-0.7cm]
\end{Rem}

{\bf 4.3. Construction of a finite almost groupoid  using  the disjoint union of two  finite almost groupoids }\\

Let  $~(G, \theta, \mu, \iota, G_{0}) $  and  $~(G^{\prime}, \theta^{\prime}, \mu^{\prime}, \iota^{\prime}, G_{0}^{\prime}) $ be two almost groupoids such that \\
$~G\cap G^{\prime}= \emptyset.$ 
On the set $~ G\coprod G^{\prime}:= G\cup  G^{\prime}~$  we define  a structure of almost groupoids as follows.

Consider the  set of composable pairs   $~G_{(2)}\cup G_{(2)}^{\prime}.~$  Here, two elements  $~x,y\in G \cup G^{\prime}~$ may be composed if and only if  they lie in the same almost groupoid $~G~$ or $~G^{\prime}.$

This almost groupoid is called the {\it disjoint union of  almost groupoids} $~G~$ and  $~G^{\prime}.~$  It is denoted by $~G\coprod G^{\prime}~$  and its  unit set is $~G_{0}\cup G_{0}^{\prime}.$

Let $~(G, G_{0})~$ be a finite almost groupoid of type $(n;m)~$ and  $~(G^{\prime}, G_{0}^{\prime})~$ be a finite almost groupoid of type $(n^{\prime};m^{\prime})~$ such that $~G\cap G^{\prime}= \emptyset.$ Then 
 the disjoint union  $~G\coprod G^{\prime}~$ is a finite almost groupoid of type $(n+n^{\prime}; m+m^{\prime}).~$

\begin{Prop} Let $ (G_{j}, G_{j, 0}) $ for $~j=\overline {1,4} $ be four finite almost groupoids.  If\\ 
$~ G_{1}\cong G_{2} $ and $~G_{3}\cong G_{4}, $ then $~ G_{1}\coprod G_{3} \cong  G_{2}\coprod G_{4}. $
\end{Prop}
\begin{Rem}~{\rm  Consider the almost groupoid $~G=B_{2}\times Q_{8},~$  described in Example 3.1 and the almost groupoid $~G^{\prime} = {\bf Z}_{4}.~$
The disjoint union  $~G\coprod G^{\prime}= (B_{2}\times Q_{8})\coprod  {\bf Z}_{4}~$  is a finite almost groupoid of type $~(20;3).$}\\[-0.7cm]
\end{Rem}

{\bf 4.4. Construction of a finite almost groupoid  using  the direct product  of two  finite almost groupoids }

Let  $~(\Gamma_{k}, \theta_{k}, \mu_{k}, \iota_{k}, \Gamma_{k,0})~$  for $~k= 1, 2~$ be two almost  groupoids. Consider\\
$~\Gamma = \Gamma_{1}\times \Gamma_{2}~$ the direct product of the sets $~\Gamma_{k},~k=1,2.~$ We give to $~\Gamma~$ a structure of  almost groupoid as follows.
 The elements $~x = (x_{1}, x_{2})~$ and $~y = (y_{1}, y_{2})~$ from $~\Gamma~$ are composable if and only if $~(x_{k},y_{k})\in \Gamma_{k,(2)}~$ for $~k=1,2 $ and
we take\\
 $~(x_{1}, x_{2} )\cdot (y_{1}, y_{2})= ( x_{1} y_{1}, x_{2} y_{2} ).~$ \\
It is easy to verify that $~(\Gamma_{1}\times \Gamma_{2},\theta_{1}\times\theta_{2},  \mu_{1}\times \mu_{2}, \iota_{1}\times \iota_{2}, \Gamma_{1,0}\times \Gamma_{2,0})~$ 
is an almost  groupoid, called the {\it direct product of almost groupoids} $~(\Gamma_{1},  \Gamma_{1,0})~$ and  $~(\Gamma_{2}, \Gamma_{2,0}).~$

Let $~(\Gamma_{1}, \Gamma_{1,0})~$ be a finite almost groupoid of type $(n_{1};m_{1})~$ and  $~(\Gamma_{2}, \Gamma_{2,0})~$ be a finite almost groupoid of type $(n_{2}; m_{2}).~$  Then 
 the direct product   $~\Gamma_{1}\times \Gamma_{2}~$ is a finite almost groupoid of type $(n_{1} n_{2}; m_{1}m_{2}).~$
\begin{Prop} Let $ (\Gamma_{k}, \Gamma_{k, 0}) $ for $~k=\overline {1,4} $ be four finite almost groupoids.\\
If $~ \Gamma_{1}\cong \Gamma_{2} $ and $~\Gamma_{3}\cong \Gamma_{4}, $ then $~ \Gamma_{1}\times \Gamma_{3} \cong  \Gamma_{2}\times \Gamma_{4}. $
\end{Prop}
\begin{Rem}~{\rm  Consider the symmetric group $ S_{3}$ of degree $3.$  This is an almost groupoid of type $ (6;1). $  Consider the almost groupoid $~B_{2}\times S_{3}~$  (see Example 3.1).
The direct product  $~ (B_{2}\times S_{3})\times  {\bf Z}_{3}~$  is a finite almost groupoid of type $~(36;2).$}\\[-0.7cm]
\end{Rem}

Author's adress\\[0.2cm]
\hspace*{0.7cm}West University of Timi\c soara. Seminarul de Geometrie \c si Topologie\\
\hspace*{0.7cm}   Department of Mathematics. Bd. V. P{\^a}rvan,no.4, 300223, Timi\c soara, Romania\\
\hspace*{0.7cm}E-mail: gheorghe.ivan@e-uvt.ro\\

\end{document}